\documentclass[11pt,reqno,a4paper]{amsart}
\usepackage[T1]{fontenc}
\usepackage[utf8]{inputenc}
\usepackage{lmodern,mathtools,amssymb,amscd,booktabs,array,microtype,xcolor}
\usepackage[a4paper,textwidth=158mm,hcentering,textheight=246mm,top=24mm,headsep=11pt,headheight=14pt]{geometry}
\usepackage[unicode,colorlinks=true,linkcolor=blue,citecolor=blue,urlcolor=blue,filecolor=blue,bookmarksnumbered]{hyperref}
\hypersetup{pdftitle={The Poincaré problem for rational first integrals},
 pdfauthor={Bo Huang, Kefeng Liu, and Liangdi Zhang}}
\numberwithin{equation}{section}
\newtheorem{thm}{Theorem}[section]
\newtheorem{lem}[thm]{Lemma}
\newtheorem{prop}[thm]{Proposition}
\newtheorem{cor}[thm]{Corollary}
\theoremstyle{definition}
\newtheorem{exa}[thm]{Example}
\newtheorem{rem}[thm]{Remark}
\theoremstyle{remark}
\newtheorem*{remark}{Remark}
\newcommand{\CC}{\mathbb C}
\newcommand{\PP}{\mathbb P}
\newcommand{\QQ}{\mathbb Q}
\newcommand{\ZZ}{\mathbb Z}
\newcommand{\OO}{\mathcal O}
\newcommand{\FF}{\mathcal F}
\newcommand{\GG}{\mathcal G}
\newcommand{\kk}{\overline{\mathbb Q}}
\DeclareMathOperator{\Sing}{Sing}
\DeclareMathOperator{\Pic}{Pic}
\DeclareMathOperator{\End}{End}
\DeclareMathOperator{\Alb}{Alb}
\DeclareMathOperator{\im}{im}
\DeclareMathOperator{\ord}{ord}
\DeclareMathOperator{\divv}{div}
\newcommand{\red}{\mathrm{red}}

\title[The Poincaré problem for rational first integrals]{The Poincaré problem for rational first integrals}
\author{Bo Huang}
\address[Bo Huang]{LMBI -- School of Mathematical Sciences, Beihang University, Beijing 100191, China}
\email{bohuang0407@buaa.edu.cn}
\author{Kefeng Liu}
\address[Kefeng Liu]{Mathematical Sciences Research Center, Chongqing University of Technology, Chongqing 400054, China}
\email{kefengliu@cqut.edu.cn}
\author{Liangdi Zhang}
\address[Liangdi Zhang]{Mathematical Sciences Research Center, Chongqing University of Technology, Chongqing 400054, China}
\email{ldzhang91@163.com}

\date{}
\makeatletter
\@ifundefined{subjclassname@2020}{%
  \@namedef{subjclassname@2020}{\textup{2020} Mathematics Subject Classification}%
}{}
\makeatother
\subjclass[2020]{Primary 32S65, 34A05; Secondary 14C17, 14Q10, 68W30}
\keywords{Poincaré problem, rational first integral, foliation, integrating factor}
\begin{document}
\begin{abstract}
We give an algorithm to decide whether a plane foliation defined over the
algebraic numbers admits a rational first integral. For pencils of large
primitive degree, a multisection inequality bounds the degree of the twelfth
power of an integrating factor. The decision uses two bounded searches, one
for a first integral and the other, if needed, for this twelfth power.
At most one candidate is tested for a logarithmic or elliptic pullback on a
cyclic cover of degree at most six. In the affirmative case, the degree of a
first integral found directly or obtained by descent bounds a final search
for a primitive first integral. We also compute its degree and the geometric
genus of its general fiber. The decision procedure extends to smooth
projective surfaces.
\end{abstract}
\maketitle

\section{Introduction}\label{sec:intro}

Poincaré asked how to recognize algebraic integrability from a plane
differential equation \cite[pp.~161--162]{Poi91}. In modern terms one seeks a
nonconstant rational function whose level curves are invariant
\cite[p.~231]{LN}. We study the following effective form of this question.

\smallskip
\noindent\textbf{Rational first integral problem.}
For a nonzero form $\omega=P\,dx+Q\,dy$ with given coprime $P,Q\in\kk[x,y]$,
\begin{enumerate}
\item[(i)] decide whether
\begin{equation}\label{integral}
  df\wedge\omega=0\qquad\text{for some }f\in\CC(x,y)\setminus\CC,
\end{equation}
\item[(ii)] in the affirmative case, compute a primitive first integral
over $\kk$, its degree and the geometric genus of its general fiber.
\end{enumerate}
The algebraic coefficients of the input are specified exactly. The degree
of $f$ is the larger of the total degrees of its coprime numerator and
denominator. We call $f$ \emph{primitive} if its general fiber is
geometrically connected after resolution.

As Poincaré observed, a bound for $\deg f$ reduces \eqref{integral} to a finite
problem. A related question is to bound the degree of a single invariant
curve. For a degree-$d$ foliation, Cerveau and Lins Neto
\cite[\S3, Theorem~1, p.~891]{CLN} proved the bound $d+2$ for a nodal
invariant curve. Carnicer \cite[p.~289]{Carnicer} proved the same bound for a
reduced invariant curve containing no dicritical singularity, that is, no
point with infinitely many invariant branches. Campillo and Carnicer
\cite{CampilloCarnicer} used proximity inequalities at infinitely near points. Genzmer
and Mol \cite{GMol} obtained bounds using local polar invariants.

For pencils, Lins Neto \cite[Main Theorem (a)--(b), p.~234]{LN} showed
that the primitive degree can be unbounded even when the foliation degree
and the analytic types of its singularities are fixed. For foliations of
general type, Pereira \cite[Theorem~1, p.~218]{Pereira} bounded the primitive
degree using the fiber genus $g$, the foliation degree and the plurigenera.
For non-isotrivial fibrations of genus $g\ge 2$, Pereira and Svaldi
\cite[\S1.4, Theorem~A, p.~457]{PS} bounded the primitive degree in terms
of $g$ and the foliation degree alone. Vassiliadis
\cite[Theorem~1.4, p.~2]{Vassiliadis} obtained a bound linear in $g$ for fixed
foliation degree, assuming non-isotriviality and $g\ge 2$.
For a foliation of general type induced by such a fibration, Lü and Tan
\cite[Corollary~1.6(i), (1.4), p.~4]{LT} bounded the fiber genus by
$4/(4-\lambda)$ when the slope $\lambda$ is less than four.

Given an upper bound for $\deg f$, one can decide whether a rational first
integral exists within that bound. Chèze \cite{Cheze} treats integer
coefficients, and Bostan, Chèze, Cluzeau and Weil
\cite[\S4.2, Theorem~25, p.~1409]{BCCW} work over an effective field of
characteristic zero. Chèze and Combot \cite{CC} use Pereira's extactic
curves \cite[\S3.2, p.~1388]{Extactic} to treat other classes of first
integrals as well.

Galindo and Monserrat \cite{GM} treated foliations whose minimal reduction
has exactly one dicritical exceptional divisor. For prescribed genus
$g\ne 1$, the test of Galindo, Monserrat and Pérez-Callejo
\cite[Algorithm~3.22, step~(4), p.~24]{GMP} for a rational first integral
may be inconclusive in one case. In the following theorem neither the
degree nor the genus is prescribed.

\begin{thm}\label{main}
There is an algorithm to decide \eqref{integral}. If a first integral exists,
the algorithm computes a primitive one over $\kk$, its degree and the
geometric genus of its general fiber.
\end{thm}

\begin{remark}
At most two bounded searches and at most one test on a cyclic cover decide
existence. On success we find a first integral $h\in\kk(x,y)$ directly or
by descent. Testing degrees up to $\deg h$ in order, skipping those
excluded by the first search, gives a primitive integral of least degree.
This minimum is unbounded even for foliations of degree one. For coprime
integers $p>q>0$, the vector field $qx\partial_x+py\partial_y$ has primitive
first integral $y^q/x^p$ of degree $p$.
\end{remark}

Darboux \cite{Darboux} used invariant curves to construct first integrals.
Jouanolou's theorem \cite{Jou78,Jouanolou} characterizes the existence of a rational
first integral by the presence of infinitely many irreducible invariant
curves. Theorem~\ref{main} makes this criterion effective and, in the
affirmative case, supplies the primitive pencil whose degree gives the
maximum in Corollary~\ref{curves}.

\begin{cor}\label{curves}
One can decide whether the induced foliation on $\PP^2$ has infinitely
many irreducible invariant curves. If it does, their maximum degree is the
degree of a primitive first integral.
\end{cor}

Corollary~\ref{curves} gives no bound for isolated invariant curves in the
absence of a pencil. In the plane a primitive integral parametrizes the
general leaves by $\PP^1$. On a projective surface their parameter curve
can have positive genus. In this case a nonconstant rational function on
the base pulls back to a function whose general level consists of several
fibers. Our method still decides existence without knowing the genus of
the base or of the general fiber.

\begin{thm}\label{surface}
Given equations over $\kk$ for a smooth connected projective surface and
a one-dimensional foliation on it, one can decide whether the foliation
admits a rational first integral over $\CC$.
\end{thm}

The key to Theorem~\ref{main} is a second degree bound. If a primitive
pencil has degree above a computable threshold $M_0$, there is a nonzero
rational function $W$ of degree at most $B_*<M_0/2$ satisfying
\begin{equation}\label{pde}
  \omega\wedge dW=12W\,d\omega.
\end{equation}
The quotient of two nonproportional solutions within this bound would be
a first integral of degree at most $2B_*$. Hence if the search up to $M_0$
fails, there is at most one such $W$ up to scale.

To bound $\deg W$ we study the special fibers of the pencil
\cite{Poi91,Poi97}. After reduction and base change by a general line
(Section~\ref{sec:pre}), the diagonal section gives an intersection inequality
controlling all but one component in each reducible fiber
(Section~\ref{sec:geometry}). The resulting multiplicity bounds determine a tensor
on the base whose pullback gives the required $W$ (Section~\ref{sec:forms}).

For $u^{12}=W$ we test whether the closed form $u\omega$ is a multiple
of $dr/r$ or comes from an elliptic curve. Combot's reduction algorithm
\cite[Theorem~3, p.~2, and \S5, (21), p.~34]{Combot} takes a symbolic
$k$-Darbouxian first integral as input and does not in general settle
the pole-free case of elliptic pullbacks for $k\in\{2,3,4,6\}$. We obtain
$W$ from the input equation and use endomorphisms to test whether the
line spanned by $u\omega$ comes from an elliptic quotient.

Section~\ref{sec:pre} recalls the reduction of singularities and the base
change induced by a multisection. In Section~\ref{sec:geometry} we prove the
multisection inequality and study fiber multiplicities. Section~\ref{sec:forms}
constructs $W$ and the associated cyclic cover. Section~\ref{sec:decision} gives
the logarithmic and elliptic tests and the two bounded searches for
deciding existence. In Section~\ref{sec:proofs} we recover a primitive first
integral and prove Theorem~\ref{main}, Corollary~\ref{curves} and
Theorem~\ref{surface}. Section~\ref{sec:examples} illustrates the method with a
pencil of conics, Halphen pencils and a quartic cover. Section~\ref{sec:conclusion} gives an example in which
writing a primitive integral as a pair of expanded polynomials requires
exponentially many terms in the bit length of the input.
\section{Preliminaries on reduction and base change}\label{sec:pre}

Let $(S_0,\FF_0)$ be $\PP^2$ with the foliation induced by $\omega$, or the foliated surface in Theorem~\ref{surface}.
By Seidenberg's reduction theorem \cite{Seidenberg}, there is a finite sequence of point blowups
\[
 (X,\GG)=(S_r,\FF_r)\xrightarrow{\pi_r}(S_{r-1},\FF_{r-1})
 \longrightarrow\cdots\xrightarrow{\pi_1}(S_0,\FF_0)
\]
such that all singularities of $\GG$ are reduced (see also Brunella \cite[Ch.~1, \S2, Theorem~1.1, p.~5]{Brunella}).
Each $\pi_i$ blows up a non-reduced singularity of $\FF_{i-1}$, and $\FF_i$ is the saturated transform of $\FF_{i-1}$.
The reduction applies to both dicritical and nondicritical singularities.
Write $\pi=\pi_1\circ\cdots\circ\pi_r$.
If $\FF_0$ is already reduced, take $r=0$ and $\pi$ to be the identity.

At each center write a saturated local defining form as $P\,dx+Q\,dy$.
In the chart $(x,y)=(s,st)$ its pullback is
\[
 \bigl(P(s,st)+tQ(s,st)\bigr)\,ds+sQ(s,st)\,dt.
\]
Let $m=\min\{\ord_0 P,\ord_0 Q\}$ and let $P_m,Q_m$ be the homogeneous parts of degree $m$.
If $P_m(1,t)+tQ_m(1,t)$ is nonzero as a polynomial, divide by $s^m$.
The exceptional curve $s=0$ is then invariant.
Otherwise divide by $s^{m+1}$, and the exceptional curve is generically transverse.
This cancellation in the two blowup charts gives the saturated transform $\FF_i$.

A singularity is reduced if the eigenvalues of the linear part of a local vector field generating the foliation can be ordered so that $\lambda_1\ne 0$ and $\lambda_2/\lambda_1\notin\QQ_{>0}$.
The reduction is effective over $\kk$.
At each stage the saturated foliation has only finitely many singular points, which can be computed from its defining equations.
Since the eigenvalues are algebraic, we can decide which points are non-reduced.
We enumerate sequences with these centers in order of increasing length, starting with the empty sequence, and stop at the first reduced model.
There are finitely many choices at each step, hence only finitely many sequences of any given length.
Seidenberg's theorem guarantees that one of them yields a reduction.

On $X$ we write $N_{\GG}=(T_X/T_{\GG})^{\vee\vee}$ for the normal bundle and $K_{\GG}=T_{\GG}^*$ for the canonical bundle of the foliation.

\begin{lem}\label{local}
If a first integral exists, it defines a morphism on $X$.
At every singularity of $\GG$ both eigenvalues are nonzero and their ratio is negative rational.
\end{lem}

\begin{proof}
At a base point of a coprime local pencil $U/V$, the germs $U-\lambda V$ for distinct $\lambda\in\CC$ have no common branch.
This would give infinitely many invariant branches.
A regular point has only one.
At a reduced singularity the two formal separatrices are smooth with distinct tangent lines \cite[\S2, pp.~3--4]{FPR} and \cite[Theorem~8(a), p.~256, and Theorem~10A, p.~259]{Seidenberg}.
Hence the first integral extends to a morphism $X\to\PP^1$.

Let $f\colon X\to B$ be the morphism with connected fibers in the Stein factorization of this map.
Each local branch of a fiber is invariant, so its reduced support is smooth or has two transverse branches.
Along a single branch, the saturation of $d(x^a)$ is regular.
At a crossing, choose local coordinates absorbing the unit so that a parameter $t$ on $B$ pulls back to $x^ay^q$ with $a,q>0$.
Thus
\[
 T_{\GG}=\OO_X\,(qx\partial_x-ay\partial_y),\qquad
 \lambda_1=q,\quad \lambda_2=-a,\quad \lambda_2/\lambda_1=-a/q.
 \qedhere
\]
\end{proof}

In the plane case a general line dominates $B$, so $B\simeq\PP^1$.
Every first integral is constant on each smooth general fiber of $f$ and hence factors through $f$.
If $\psi\colon\PP^1\to\PP^1$ has positive degree, a general fiber of the composite consists of $\deg\psi$ fibers of the pencil.
Hence
\[
 \deg(\psi\circ f)=(\deg\psi)\deg f.
\]
Thus the primitive first integrals are exactly those of least degree.

\subsection*{Fibers and their degrees}
For the geometric arguments assume that $f\colon X\to B$ exists and work over $\CC$.
Write $b=g(B)$ and let $F$ be a general fiber.
In the plane case $H$ denotes the pullback of a line.
In the general case take $H$ very ample on $X$.
Put
\[
 M=H\cdot F,\qquad c=N_{\GG}\cdot H.
\]
Write line bundles additively.
For a blowup $\sigma$ with exceptional curve $E$, let $k$ be the exponent cancelled above.
The saturated transform $\FF'$ has normal bundle $N_{\FF'}=\sigma^*N_{\FF}-kE$.
In the plane case $H$ is orthogonal to all exceptional divisors.
Thus $N_{\FF_0}\simeq\OO_{\PP^2}(d+2)$ and $K_{\GG}=K_X+N_{\GG}$ give
\[
 M=\deg f,\qquad H^2=1,\qquad K_{\GG}\cdot H=d-1,\qquad c=d+2.
\]
For $z\in B$ write
\begin{equation}\label{fiber}
 F_z=\sum_i m_iC_i,\qquad e_i=H\cdot C_i,\qquad
 M=\sum_i m_ie_i,\qquad D_z=\sum_i e_i.
\end{equation}
Thus $D_z$ is the degree of the reduced support.
We retain exceptional components with $e_i=0$.

Along $C_i$, the divisorial order of $df$ is $m_i-1$.
At a crossing as in Lemma~\ref{local}, the remaining image ideal is $(x,y)$, with double dual $\OO_X$.
Thus the double dual of the image of $df\colon T_X\to f^*T_B$ is $N_{\GG}$.
Using $K_{\GG}=K_X+N_{\GG}$, we may write the canonical bundle formula of L\"u and Tan \cite[\S4.1, (4.2), p.~18]{LT} in the form
\[
 N_{\GG}\simeq f^*T_B\otimes\OO_X\Bigl(-\sum_z(F_z-F_{z,\red})\Bigr).
\]
Intersecting with $H$ gives
\begin{equation}\label{normal}
 c=(2-2b)M-\sum_z(M-D_z),
\end{equation}
where only the nonreduced fibers contribute.

\subsection*{Base change by a multisection}
Choose a smooth irreducible $L\in|H|$ meeting the reduced supports of the finitely many nonsmooth fibers transversely at smooth points of the supports.
A general line in the plane or a general hyperplane section on $X$ suffices.
Tangencies with smooth fibers are allowed.

The construction and Theorem~\ref{estimate} apply more generally to any such smooth irreducible multisection, with $H=[L]$.

Let $h=f|_L$.
Resolve the normalization of $X\times_B L$ without changing its smooth locus.
The diagonal lifts generically and extends by properness to a section $\Gamma$ of $p$ in the diagram
\[
 \begin{CD}
 X_L @>{g}>> X\\
 @V{p}VV @VV{f}V\\
 L @>{h}>> B
 \end{CD}
 \qquad
 \deg g=\deg h=M,\qquad g|_\Gamma\colon\Gamma\xrightarrow{\sim}L.
\]
The base change is integral since $f$ is flat over $B$ with geometrically integral generic fiber.

\begin{lem}\label{diagonal}
The normal bundle of the section satisfies
\[
 N_{\Gamma/X_L}\simeq T_{\GG}|_L,\qquad \Gamma^2=-K_{\GG}\cdot H.
\]
\end{lem}

\begin{proof}
Write $\gamma\colon L\to X_L$ for the section.
Where $f$ is smooth, so is $p$, including at tangencies of $L$ with a fiber.
Since $dp\circ d\gamma=1$, the normal line is $\gamma^*T_{X_L/L}$, identified by base change with $T_{\GG}|_L$.

At $x\in L\cap C_i$ in a nonsmooth fiber, transversality gives
\[
 t=u^{m_i}\ \text{on } X,\qquad t=s^{m_i}\ \text{on } L.
\]
Normalization separates the branches $u=\zeta s$, $\zeta^{m_i}=1$.
On the diagonal branch $g$ is a local isomorphism, so the identification extends across $x$.
Hence $\Gamma^2=\deg(T_{\GG}|_L)=-K_{\GG}\cdot H$.
\end{proof}

Fix $C_j\subset F_z$.
For each $x\in h^{-1}(z)$ write $Z_x$ for the part of the total pullback $g^*C_j$ supported over $x$.

\begin{lem}\label{vertical}
If $F_z$ is reducible and $x\in L\cap C_i$, then
\begin{equation}\label{dx}
 g_*Z_x=m_iC_j,\qquad Z_x^2=m_iC_j^2,\qquad \Gamma\cdot Z_x=\delta_{ij}.
\end{equation}
\end{lem}

\begin{proof}
Take a small analytic disk $V$ about $z$ and the component $U$ of $h^{-1}(V)$ containing $x$.
Transversality gives $\deg(U\to V)=m_i$.
The restricted map $p^{-1}(U)\to f^{-1}(V)$ is proper of generic degree $m_i$ and pulls $C_j$ back to $Z_x$.
The projection formula gives $g_*Z_x=m_iC_j$.
Components contracted to points contribute zero.

The parts over distinct $x$ are disjoint, so
\[
 Z_x^2=Z_x\cdot g^*C_j=(g_*Z_x)\cdot C_j=m_i C_j^2.
\]
On the diagonal branch in Lemma~\ref{diagonal}, $\Gamma$ meets $Z_x$ once transversely if $i=j$ and misses it otherwise.
\end{proof}

\section{The multisection inequality and fiber multiplicities}\label{sec:geometry}

The identity \eqref{normal} involves the unknown degrees $D_z$.
The diagonal section and the vertical divisors of Lemmas~\ref{diagonal} and~\ref{vertical} bound the contribution of each component.

\begin{thm}\label{estimate}
Let $H$ be the class of a multisection as in Section~\ref{sec:pre}.
For every component $C_j$ of a reducible fiber,
\begin{equation}\label{star}
 \frac{e_j}{m_j}\left(1-\frac{m_je_j}{M}\right)
 \le (-C_j^2)\left(K_{\GG}\cdot H+\frac{H^2}{M}\right).
\end{equation}
More generally, let $\mathcal C$ consist of one component from each of finitely many distinct reducible fibers.
Writing $m_C$ for the multiplicity and $e_C=H\cdot C$, we have
\begin{equation}\label{summed}
 \sum_{C\in\mathcal C}\frac{e_C}{m_C(-C^2)}
 \left(1-\frac{m_Ce_C}{M}\right)\le K_{\GG}\cdot H+\frac{H^2}{M}.
\end{equation}
For the pullback of a plane line, the right side of \eqref{summed} is $d-1+1/M$.
\end{thm}

\begin{proof}
Set $A_L=g^*H-M\Gamma$.
A general fiber of $p$ meets $g^*H$ in degree $M$ and $\Gamma$ in degree one.
Hence $A_L$ is orthogonal to the fiber.
By Lemma~\ref{diagonal},
\begin{equation}\label{A}
 A_L^2=MH^2-2MH^2+M^2\Gamma^2
 =-M^2\left(K_{\GG}\cdot H+\frac{H^2}{M}\right).
\end{equation}
For each chosen $C_j\subset F_z$ take the divisors $Z_x$ of Lemma~\ref{vertical}.
They are vertical and pairwise disjoint.
Connectedness and $F_z\cdot C_j=0$ give $C_j^2<0$, hence $Z_x^2<0$.

Since a fiber has self-intersection zero, the intersection form on its orthogonal complement is negative semidefinite by the signature statement of the Hodge index theorem \cite[Ch.~V, \S1, Theorem~1.9 and Remark~1.9.1, p.~364]{Hart}.
Thus
\[
 0\ge\left(A_L-\sum_x\frac{A_L\cdot Z_x}{Z_x^2}Z_x\right)^2
 =A_L^2+\sum_x\frac{(A_L\cdot Z_x)^2}{-Z_x^2}.
\]
For a fixed $z$, each $C_i$ meets $L$ in $e_i$ points.
At each of them \eqref{dx} gives $A_L\cdot Z_x=m_i e_j-M\delta_{ij}$.
Hence
\[
 \begin{aligned}
 (-C_j^2)\sum_{h(x)=z}\frac{(A_L\cdot Z_x)^2}{-Z_x^2}
 &=\sum_i\frac{e_i}{m_i}(m_ie_j-M\delta_{ij})^2\\
 &=M^2\frac{e_j}{m_j}\left(1-\frac{m_je_j}{M}\right).
 \end{aligned}
\]
Substituting this expression in the Hodge index inequality and dividing by $M^2$, we obtain \eqref{summed} in view of \eqref{A}.
For a single component $C_j$ this gives \eqref{star}.
\end{proof}

Return to the two choices of $H$ in Section~\ref{sec:pre}.
In the plane, taking $\mathcal C=\varnothing$ shows that $d=0$ forces $M=1$.
Example~\ref{conics} shows why the term $1/M$ is essential.

\subsection*{The components of a fiber}
Let $n=\#\Sing(\GG)$.
At $p\in\Sing(\GG)$ write the eigenvalue ratio as $-a_p/b_p$ in lowest terms, with $a_p,b_p>0$.
Set
\[
 R=\prod_{p\in\Sing(\GG)}\max(a_p,b_p),\qquad
 A_0=\begin{cases}
 d&\text{in the plane},\\
 |K_{\GG}\cdot H|+H^2&\text{for very ample }H.
 \end{cases}
\]
The empty product is one.
In either case $A_0$ bounds the right side of \eqref{summed}.

\begin{lem}\label{ratios}
Each fiber has at most $n+1$ components.
If $h_0=\gcd_i m_i$, then
\[
 m_i/h_0\le R,\qquad m_i/m_j\le R,\qquad -C_j^2\le nR.
\]
Choose $j_*$ maximizing $m_ie_i$.
For every $j\ne j_*$,
\begin{equation}\label{secondary}
 e_j\le B_{\mathrm{mult}}m_j,\qquad B_{\mathrm{mult}}=1+2A_0nR.
\end{equation}
\end{lem}

\begin{proof}
Every crossing is a singularity of $\GG$, so the connected dual graph has at most $n$ edges and $n+1$ vertices.
A node on a single irreducible component gives a loop in the graph and belongs to no spanning tree.
Orient a spanning tree from a root and write $p_\varepsilon/q_\varepsilon$ for the reduced ratio of child to parent multiplicity on each tree edge.

For the path $P_i$ from the root to $C_i$, the integers
\[
 t_i=\prod_{\varepsilon\in P_i}p_\varepsilon
 \prod_{\varepsilon\notin P_i}q_\varepsilon\le R
\]
have the prescribed ratios by Lemma~\ref{local}.
Both products range over tree edges.
Thus $m_i/h_0=t_i/\gcd_j t_j\le R$ and $m_i/m_j=t_i/t_j\le R$.

Since the crossings are transverse,
\[
 -C_j^2=\sum_{i\ne j}\frac{m_i}{m_j}(C_i\cdot C_j)\le nR.
\]
For $j\ne j_*$ we have $2m_je_j\le M$, so \eqref{star} gives
\[
 e_j\le 2m_j(-C_j^2)A_0\le 2m_jnRA_0\le B_{\mathrm{mult}}m_j.
 \qedhere
\]
\end{proof}

\subsection*{The degree of a reduced fiber}
The number of nonreduced fibers is at most
\[
 S=\begin{cases}
 n+3&\text{in the plane},\\
 n+4+2|c|&\text{for very ample } H.
 \end{cases}
\]
Indeed, each reducible fiber contains a singularity of $\GG$.
An irreducible nonreduced fiber contributes at least $M/2$ to $\sum_z(M-D_z)$, which by \eqref{normal} is less than $2M$ in the plane and at most $2M+|c|$ in general.

Put $b_z=m_{j_*}$ in each nonreduced fiber.
Observe that this multiplicity may be one and need not coincide with $\gcd_i m_i$.
The degree of the chosen component cancels in the difference
\begin{equation}\label{error}
 D_z-\frac{M}{b_z}=\epsilon_z,\qquad
 \epsilon_z=\sum_{j\ne j_*}\left(1-\frac{m_j}{b_z}\right)e_j.
\end{equation}
For small $b_z$ we bound $|\epsilon_z|$.
For large $b_z$, $m_j\ge b_z/R$ gives $D_z\le RM/b_z$.

Accordingly, we put $L_0=84SR$ and divide the nonreduced fibers into the two classes
\[
 I=\{z:b_z\le L_0\},\qquad J_\infty=\{z:b_z>L_0\}.
\]
For $z\in I$, Lemma~\ref{ratios} gives $m_j\le RL_0$ and
\begin{equation}\label{other}
 \sum_{j\ne j_*}e_j\le J_0:=(n+1)B_{\mathrm{mult}}RL_0.
\end{equation}
Consequently
\begin{equation}\label{errorsum}
 \sum_{z\in I}|\epsilon_z|\le E:=S(1+R)J_0,\qquad
 \sum_{z\in J_\infty}D_z\le\frac{SRM}{L_0}=\frac{M}{84}.
\end{equation}

\subsection*{The multiplicity balance}
Assign the auxiliary weights
\[
 \beta_z=\begin{cases}
 b_z&z\in I,\\
 \infty&z\in J_\infty,\\
 1&\text{otherwise}.
 \end{cases}
 \qquad U=2b+\sum_{z\in B}(1-1/\beta_z),\qquad 1/\infty=0.
\]
Substituting \eqref{error} in \eqref{normal} only for $z\in I$ gives
\begin{equation}\label{balance}
 (U-2)M=\sum_{z\in I}\epsilon_z+\sum_{z\in J_\infty}D_z-c.
\end{equation}
To apply \eqref{balance}, we bound the gap between $U$ and $2$.

\begin{lem}\label{gap}
For any finite list of nonunit weights in $\{2,\ldots,L_0\}\cup\{\infty\}$ with $L_0\ge84$,
\[
 U>2\implies U-2\ge 1/42,\qquad U<2\implies 2-U\ge 1/L_0.
\]
Equality $U=2$ occurs for $b=1$ with no nonunit weights, or for $b=0$ with one of the six lists
\begin{equation}\label{signatures}
 (\infty,\infty),\quad (2,2,\infty),\quad (2,2,2,2),\quad
 (3,3,3),\quad (2,4,4),\quad (2,3,6).
\end{equation}
\end{lem}

\begin{proof}
Each nonunit weight contributes between $1/2$ and $1$.
For $b\ge1$ this gives either $b=1$ with no such weights or $U\ge5/2$.

Let $b=0$.
With at most two terms, equality requires two infinite weights and any deficit is at least $1/L_0$.
Four or more terms give equality for four twos and otherwise an excess of at least $1/6$.

For three weights $a\le h\le k$, the only pairs $(a,h)$ that can give equality or a deficit are listed below.
\[
 U-2=1-\frac1a-\frac1h-\frac1k
 =\begin{cases}
 -1/k&(a,h)=(2,2),\\
 1/6-1/k&(a,h)=(2,3),\\
 1/4-1/k&(a,h)=(2,4),\\
 1/3-1/k&(a,h)=(3,3).
 \end{cases}
\]
The other pairs give an excess of at least $1/10$ if $a=2$ and $1/6$ if $a\ge3$.
The smallest positive excess is $1/42$ at $(2,3,7)$.
A deficit for three weights is either $1/k$ or at least $1/30$, attained at $(2,3,5)$.
\end{proof}

\begin{prop}\label{trichotomy}
Set $D_0=E+|c|$ and $M_0=L_0D_0$.
If $M>M_0$, then
\begin{equation}\label{large}
 U=2,\qquad \sum_{z\in J_\infty}D_z\le D_0.
\end{equation}
\end{prop}

\begin{proof}
By \eqref{errorsum}, \eqref{balance} and Lemma~\ref{gap},
\[
 \begin{aligned}
 U>2&\implies M/42\le E+M/84-c\le D_0+M/84,\\
 U<2&\implies M/L_0\le c-\sum_{z\in I}\epsilon_z-\sum_{z\in J_\infty}D_z\le D_0.
 \end{aligned}
\]
The first line gives $M\le84D_0$ (even $84E$ in the plane), the second $M\le L_0D_0$.
Both contradict $M>M_0$.
Hence $U=2$, and \eqref{balance} gives $\sum_{z\in J_\infty}D_z=c-\sum_{z\in I}\epsilon_z\le D_0$.
\end{proof}

Thus a plane pencil of primitive degree above $M_0$ has either a nonreduced fiber of support degree at most $D_0$ or one of the four finite lists in \eqref{signatures}.
In the latter case \eqref{other} bounds the total degree off the chosen component of each nonreduced fiber by $J_0\le D_0$.
Example~\ref{halphen} exhibits a multiple fiber of bounded support degree and unbounded multiplicity.
\section{A bounded integrating factor}\label{sec:forms}

Assume $M>M_0$. In a local parameter $t$ at $z$, a rational $q$-differential
$\xi=h(t)(dt)^{\otimes q}$ has order $\ord_z h$. Under a map $\varphi$ of
smooth curves given locally by $t=s^m$ at $y$ over $z$, differentiation gives
\[
  \ord_y(\varphi^*\xi)=m\ord_z\xi+q(m-1).
\]
The same computation applies on a transverse disk at a general point of a
fiber component of multiplicity $m$. To obtain order zero on a chosen
component over $I$, we therefore prescribe a pole of order $q(1-1/m)$ on
the base. We take $q=12$, a common multiple of all finite weights
in \eqref{signatures}.

\subsection*{The tensor}
Mark the values $z_i$ with $\beta_i=\beta_{z_i}>1$.
By Proposition~\ref{trichotomy},
\[
  \sum_i(1-1/\beta_i)=2-2b,\qquad
  s_i\coloneqq 12(1-1/\beta_i)\in\ZZ.
\]
Choose $t$ with all $z_i$ finite if $b=0$, and a nonzero regular
differential $\nu$ on $B$ if $b=1$. Set
\[
  \eta=
  \begin{cases}
   (dt)^{\otimes 12}\big/\prod_i(t-z_i)^{s_i} & b=0,\\
   \nu^{\otimes 12} & b=1,
  \end{cases}
  \qquad \tau=f^*\eta.
\]
In genus zero $\sum_i s_i=24$, so $\eta$ has order zero at infinity.

\begin{lem}\label{cancel}
As a rational section of $(N_{\GG}^*)^{\otimes 12}$, the tensor $\tau$
satisfies
\begin{equation}\label{divbound}
  \sum_{C\subset X}|\ord_C\tau|(H\cdot C)
  \le B_*\coloneqq 12(E+D_0),\qquad 2B_*<M_0.
\end{equation}
\end{lem}

\begin{proof}
Since the conormal inclusion has no divisorial zeros, the transverse
calculation above gives, along $C_i\subset F_z$,
\begin{equation}\label{order}
  \ord_{C_i}\tau=12(m_i-1)-12m_i(1-1/\beta_z)=12(m_i/\beta_z-1).
\end{equation}
Horizontal curves have order zero by separability.

For $z\in I$, $m_{j_*}=\beta_z$, so the order along the chosen component
is zero. Over $J_\infty$ the order is always $-12$.
By \eqref{other} and \eqref{large},
\[
  \sum_C|\ord_C\tau|(H\cdot C)
  \le 12(1+R)SJ_0+12\sum_{z\in J_\infty}D_z
  \le 12(E+D_0).
\]
Also $2B_*\le 48D_0<M_0$.
\end{proof}

\subsection*{The cyclic cover}
For $b=0$ let $\ell$ be the least common multiple of the finite marked
weights, with $\ell=1$ for an empty list. Write $r_i=\ell(1-1/\beta_i)$.
Let $B_1$ be the smooth projective model of
\begin{equation}\label{cover}
  v^\ell=\prod_i(t-z_i)^{r_i},\qquad \nu=\frac{dt}{v}.
\end{equation}
The six possibilities are
\[
  \begin{array}{c|c|c|c}
   (\beta_i)&\ell&(r_i)&\nu\\ \hline
   (\infty,\infty)&1&(1,1)&\text{logarithmic}\\
   (2,2,\infty)&2&(1,1,2)&\text{logarithmic}\\
   (2,2,2,2)&2&(1,1,1,1)&\text{elliptic}\\
   (3,3,3)&3&(2,2,2)&\text{elliptic}\\
   (2,4,4)&4&(2,3,3)&\text{elliptic}\\
   (2,3,6)&6&(3,4,5)&\text{elliptic}
  \end{array}
\]
If $b=1$, use the identity cover $B_1=B$ with $\ell=1$.

\begin{lem}\label{base}
The cover $B_1\to B$ is cyclic of degree $\ell$ and pulls $\eta$ back to
$\nu^{\otimes 12}$. The first two rows give $\nu=\lambda\,dr/r$ in a
rational coordinate $r$. In all other cases $B_1$ has genus one and
$\nu$ is regular and nowhere zero.
\end{lem}

\begin{proof}
We may assume $b=0$. In each row $\gcd(\ell,r_1,\ldots,r_s)=1$, where $s$
is the number of marked values. For $\ell=1$ the cover is the identity.
For $\ell>1$, Kummer theory gives a cyclic cover of degree $\ell$ with
ramification index $\ell/\gcd(\ell,r_i)$ over $z_i$
\cite[\S3.7, Proposition 3.7.3(a)--(b), (3.95), p.~122]{Stichtenoth}.
Since $12r_i=\ell s_i$, the tensor pulls back as asserted.

At a marked value of finite weight the index is $\beta_i$. Thus
\[
  \ord(dt)=\ord(v)=\beta_i-1.
\]
At infinity the cover is unramified and both orders are $-2$, since
$\sum_i r_i=2\ell$. Each infinite weight gives $\ell$ simple poles of $\nu$.

In the first two rows the cover is the identity or a double cover branched
at two points. Sending the two poles to zero and infinity gives
$\lambda\,dr/r$. In the remaining rows $\divv(\nu)=0$, so $B_1$ has genus
one.
\end{proof}

\subsection*{The equation on the original surface}
Fix a rational frame $\theta$ of $N_{\GG}^*$ and write
$\tau=W\theta^{\otimes 12}$. At a prime divisor $C$, compute orders in a
local frame of $N_{\GG}^*$. Changing this frame multiplies the coefficients
by units, so
\[
  \ord_C W=\ord_C\tau-12\ord_C\theta.
\]
For any $u^{12}=W$,
\begin{equation}\label{frame}
  d(u\theta)=0\quad\Longleftrightarrow\quad
  \theta\wedge dW=12W\,d\theta,
\end{equation}
since $du/u=dW/(12W)$. For two nonzero solutions $W_1,W_2$, division by
$W_i$ and subtraction give
\begin{equation}\label{quotient}
  \theta\wedge d(W_1/W_2)=0.
\end{equation}

\begin{prop}\label{forms}
Adjoining $u$ gives an extension of degree $\ell$ on which $u\theta$ is,
up to a constant, the pullback of $\nu$. In particular $W$ solves
\eqref{frame}.
\end{prop}

\begin{proof}
In genus zero put $w=t\circ f$ and write $dw=\gamma\theta$.
On the base change by $B_1$ we have
\begin{equation}\label{tensor}
  W=\frac{\gamma^{12}}{\prod_i(w-z_i)^{s_i}}
  =\left(\frac{\gamma}{v}\right)^{12},\qquad
  \frac{\gamma}{v}\theta=\frac{dw}{v}.
\end{equation}
The base change has degree $\ell$ because the generic fiber is
geometrically integral. Taking $u=\gamma/v$ gives $v=\gamma/u$, so $u$
generates the extension. All twelfth roots differ by constants.

For $b=1$, the function $u=f^*\nu/\theta$ belongs to the original field
and satisfies $u^{12}=W$. In both cases $u\theta$ is pulled back from a
curve, so it is closed and \eqref{frame} gives the equation for $W$.
In the elliptic case the map extends on any smooth projective model,
since every exceptional rational curve maps to a point.
\end{proof}

\begin{cor}\label{planefactor}
If a primitive plane pencil has degree $M>M_0$, then \eqref{pde} has
a nonzero rational solution of degree at most $B_*$, unique up to scale
within this bound.
\end{cor}

\begin{proof}
With $\theta=\omega$, Proposition~\ref{forms} gives a solution of
\eqref{pde}. Let $\widetilde C$ be the strict transform on $X$ of
the closure of an affine prime curve $C$. Since $P,Q$ are coprime,
$\ord_{\widetilde C}\omega=0$, hence $\ord_C W=\ord_{\widetilde C}\tau$.
Also $H\cdot\widetilde C=\deg C$. For $W=A_1/A_2$ in lowest terms,
\[
  \deg A_1+\deg A_2
  =\sum_{C\subset\mathbb A^2}|\ord_C W|\deg C\le B_*
\]
by \eqref{divbound}. In particular $\deg W\le B_*$. For two nonzero
solutions of degree at most $B_*$, the quotient in \eqref{quotient} has
degree at most $2B_*<M$. Minimality of $M$ forces it to be constant.
\end{proof}
\section{Arithmetic tests and the decision theorems}\label{sec:decision}

In a projective embedding over $\kk$, a rational first integral over $\CC$ is a quotient
of homogeneous forms of the same degree. At that degree the first integral equation and
linear independence of the restrictions to $X$ are constructible conditions over $\kk$.
By the weak Nullstellensatz, these conditions have a solution over $\kk$ whenever they have
one over $\CC$. Elimination makes this test effective
\cite[Ch.~3 and Ch.~4, \S1, Theorem~1, p.~177, and \S7, Theorem~7, p.~226]{CLO}.
Stein factorization then gives a fibration over $\kk$. Its marked values are algebraic,
so the cover and differential of Section~4 can also be chosen over $\kk$.

All input data in Sections~\ref{sec:logarithmic}--\ref{sec:recognition} are given over $\kk$.
Each computation uses a finite extension of a number field. Divisors are computed on
smooth affine charts. For the computation of spaces of sections by graded free resolutions,
see \cite[\S4, Theorem~4.1 and Corollary~4.2, p.~4412]{EFS}.

Let $Y$ be a smooth connected projective surface and $\alpha$ a nonzero rational one-form
on $Y$. Lemma~\ref{base} leads to two cases. A logarithmic differential $\lambda\,dr/r$
has a pole, whereas the pullback of a regular elliptic differential is regular.

\subsection{Logarithmic differentials}\label{sec:logarithmic}
At a prime divisor with uniformizer $t$, write $r=t^m w$ with $w$ a unit. Then
\[
  \frac{dr}{r}=m\frac{dt}{t}+\frac{dw}{w}.
\]
The residue $m$ is independent of $t$, since a change of uniformizer adds a regular term
to $dt/t$. Thus the residues of $dr/r$ determine $\divv(r)$. If the differential is known
only up to scale, we must decide whether some positive multiple of a given divisor is principal.

\begin{lem}\label{torsion}
For a divisor $D$ on $Y$ one can decide whether $\OO_Y(D)$ is torsion and, if so,
find $a>0$ and $r_a$ with $\divv(r_a)=aD$.
\end{lem}

\begin{proof}
Choose a smooth very ample curve $C\subset Y$ and a number field over which $Y,C,D$
are defined. If $D\cdot C\ne0$, torsion is impossible. Otherwise $\OO_C(D)$ gives a
rational point of the Jacobian $J$ of $C$.

Over $\CC$, the Lefschetz hyperplane theorem \cite[Ch.~1, \S1.2.2, pp.~31--32]{Voisin}
and the Kummer sequence give, for every $m>0$,
\[
  \pi_1(C)\twoheadrightarrow\pi_1(Y)
  \quad\Longrightarrow\quad
  \Pic(Y)[m]\hookrightarrow\Pic(C)[m].
\]
Triviality is unchanged by extension of algebraically closed fields.

Following Risch \cite[pp.~607--608]{Risch}, choose two places of good reduction of
distinct residue characteristics. For the reduced Jacobians $J_i$ over the residue
fields $k_i$, put
\[
  a=\#J_1(k_1)\,\#J_2(k_2).
\]
Reduction is injective on prime-to-characteristic torsion, so $a$ kills every rational
torsion point of $J$. Counting points on each reduced curve over extensions of degrees
$1,\ldots,2g(C)$ determines its zeta function and hence the order of its Jacobian.

By injectivity on torsion the same $a$ kills $\OO_Y(D)$ if it is torsion. Thus
\[
  \OO_Y(D)\text{ is torsion}
  \quad\Longleftrightarrow\quad aD\text{ is principal}
  \quad\Longleftrightarrow\quad H^0(Y,\OO_Y(aD))\ne0.
\]
Indeed, the divisor of a nonzero section is orthogonal to the ample curve $C$ and hence
trivial. If the section is represented by $w$, then $r_a=1/w$ satisfies $\divv(r_a)=aD$.

Here one can compute the sections as rational functions. Fix a projective
embedding and choose a nonzero homogeneous section $s$ with
$\divv(s)\ge (aD)_+$, the positive part of $aD$. A product of equations
vanishing on its components, with the prescribed multiplicities, suffices.
Multiplying by a power of a linear form if necessary, take its degree $m$
large enough that all sections of $\OO_Y(m)$ are restrictions of forms.
A graded free resolution of the homogeneous ideal gives such a bound.
Then the required functions are $w=t/s$, where $t$ ranges over the forms of
degree $m$ modulo the ideal of $Y$ satisfying
\[
  \divv(t)\ge \divv(s)-aD .
\]
Indeed this is precisely the condition $\divv(w)+aD\ge0$, and conversely
$ws$ is regular for every such $w$ by normality. The vanishing conditions
are linear in the coefficients of $t$. On an affine chart they are membership
conditions in the corresponding symbolic powers of the prime ideals,
computable by primary decomposition.
\end{proof}

\begin{prop}\label{log}
For a nonzero rational one-form $\alpha$ on $Y$, one can decide whether
$\alpha=\lambda\,dr/r$ for some $\lambda\in\kk^*$ and $r\in\kk(Y)^*$.
\end{prop}

\begin{proof}
There must be a pole. At every prime pole $D_i$, with parameter $t_i$, check that for
some $\lambda_i\in\kk^*$,
\[
  \alpha-\lambda_i\,dt_i/t_i\quad\text{is regular at }D_i,\qquad
  \lambda_i/\lambda_1\in\QQ.
\]
If these conditions hold, write $\lambda_i=\lambda_0 n_i$ with integers of gcd one and
put $D=\sum_i n_iD_i$. Any representation forces
\[
  \divv(r)=kD,\qquad \lambda=\lambda_0/k
  \qquad(k\in\ZZ\setminus\{0\}).
\]
If Lemma~\ref{torsion} rules out torsion, no representation exists. Otherwise it gives
$aD=\divv(r_a)$. The forms $\alpha$ and $(\lambda_0/a)\,dr_a/r_a$ are logarithmic
at the generic point of each prime pole and have equal residues there. Their difference
extends to a regular one-form on $Y$, which may be nonzero. We therefore test
\[
  \alpha=\frac{\lambda_0}{a}\frac{dr_a}{r_a}.
\]
If a representation exists, $r_a^k/r^a$ has divisor zero and is constant by projectivity.
Taking its logarithmic differential gives the equality, which is also sufficient.
\end{proof}

\subsection{Elliptic differentials}\label{sec:elliptic}
For regular $\alpha$, choose an abelian variety $A$ and a morphism $a\colon Y\to A$ with
\[
  a^*\colon V_A:=H^0(A,\Omega_A^1)\xrightarrow{\ \sim\ }H^0(Y,\Omega_Y^1),
  \qquad \ell_\alpha=(a^*)^{-1}(\kk\alpha).
\]
The Albanese map has this property, so enumeration of smooth connected projective groups
and morphisms over $\kk$ terminates. Elimination checks the group laws and compatibility
on affine charts, and linear algebra checks $a^*$.

After translation $a$ sends a base point to zero. The induced map
$\varphi\colon\Alb(Y)\to A$ is an isogeny because it induces an isomorphism on differentials.

To test whether $\alpha$ comes from an elliptic curve, we first compute a $\QQ$-basis of
$\End^0(A):=\End(A)\otimes_{\ZZ}\QQ$. The key is to know when to stop enumerating
endomorphisms.

\begin{lem}[Stopping criterion for the endomorphism rank]\label{endrank}
Let $A$ be an abelian variety over a number field $K_0$. Write $\End(A)=\End_{\kk}(A)$
and let $A[m]$ denote the geometric $m$-torsion. Put $L=K_0(A[3])$ and
$G_L=\operatorname{Gal}(\kk/L)$. Fix a prime $\ell$ and an effective enumeration
$u_1,u_2,\ldots$ of $\End_L(A)$. For $n\ge1$ put
\[
  C_n=\End_{G_L}(A[\ell^n]),\qquad
  V_n=\im\bigl(C_n\longrightarrow\End(A[\ell])\bigr),\qquad
  W_n=\bigl\langle u_j|_{A[\ell]}:1\le j\le n\bigr\rangle_{\mathbb F_\ell},
\]
where the arrow is restriction. At stage $n$ one can compute both bounds
\[
  \dim_{\mathbb F_\ell}W_n\le\operatorname{rank}_{\ZZ}\End(A)
  \le\dim_{\mathbb F_\ell}V_n.
\]
Stop at the first stage at which the two dimensions agree. Such a stage exists.
Any subfamily of $u_1,\ldots,u_n$ whose restrictions form a basis of $W_n$ is then a
$\QQ$-basis of $\End^0(A)$.
\end{lem}

\begin{proof}
By Silverberg \cite[Theorem~2.4, p.~255]{Silverberg}, all geometric endomorphisms are defined
over $L$. Thus $R:=\End_L(A)=\End(A)$. For the upper bound we use Lombardo
\cite[\S3, Lemma~3.2 and the algorithm following it]{Lombardo}. The lemma holds in every
dimension. We compute the lower bound in the same space $\End(A[\ell])$.

\emph{The two computations.}
Compute $L$ by adjoining the coordinates of the solutions of $[3]P=0$ to $K_0$.
Fix an $\mathbb F_\ell$-basis of $A[\ell]$. To enumerate $R$, list finite collections
of principal opens in affine charts of $A$ and formulas over $L$ for maps from these
opens to affine charts of $A$. Elimination checks coverage, regularity, agreement on
overlaps and preservation of the origin and addition. Every endomorphism admits such a
finite description by quasi-compactness.

At stage $n$ evaluate the next verified map $u_n$ on the fixed basis. Write its matrix
as a single column and append it to the preceding columns. Their rank over
$\mathbb F_\ell$ is $\dim W_n$.

At the same stage solve $[\ell^n]P=0$ and compute the splitting field
$L_n=L(A[\ell^n])$ over $L$. Choose lifts of the fixed basis under $[\ell^{n-1}]$.
They form a basis of $A[\ell^n]$ over $\ZZ/\ell^n\ZZ$, since $[\ell^{n-1}]$
identifies $A[\ell^n]/\ell A[\ell^n]$ with $A[\ell]$. Compute generators $S_n$
of $\operatorname{Gal}(L_n/L)$ and their matrices $M_\sigma$ by acting on the
coordinates of the lifts. Solve
\[
  XM_\sigma\equiv M_\sigma X\pmod{\ell^n}\qquad(\sigma\in S_n)
\]
by Smith normal form. The solutions form $C_n$. Reducing generators of this module
modulo $\ell$ and taking their span gives $V_n$. Thus only the solutions modulo $\ell$
that lift to level $n$ contribute to the upper bound.

\emph{Validity of the bounds.}
The additive group of $R$ is free of finite rank, since over $\CC$ an endomorphism
is determined by its action on the period lattice. An endomorphism killing $A[\ell]$
factors over $L$ through the quotient $[\ell]\colon A\to A$, so the kernel of
restriction to $A[\ell]$ is exactly $\ell R$. We may therefore regard $R/\ell R$ as
a subspace of $\End(A[\ell])$ of dimension $\operatorname{rank}_{\ZZ}R$.
Each element of $R$ acts $G_L$-equivariantly at every level. Restriction from one level
to the preceding one gives
\[
  W_n\subseteq W_{n+1}\subseteq R/\ell R\subseteq V_{n+1}\subseteq V_n.
\]

\emph{Termination.}
The enumeration eventually includes representatives of a basis of $R/\ell R$, so
$W_n=R/\ell R$ for all large $n$. To prove the corresponding assertion for $V_n$,
take $x\in\bigcap_{n\ge1}V_n$. Its lifts in $C_n$ form a finite nonempty set at each
level. Joining each lift to its restriction at the preceding level gives a finitely
branching tree with vertices at every level. By K\"onig's lemma it has an infinite
branch. For the lifts $X_n$ along this branch and $P\in A[\ell^{n+1}]$, restriction gives
$X_n([\ell]P)=X_{n+1}([\ell]P)=[\ell]X_{n+1}(P)$. Thus the $X_n$ commute with the
transition maps $[\ell]$ and define a $G_L$-equivariant endomorphism of
$T_\ell A=\varprojlim_n A[\ell^n]$ reducing to $x$. Conversely, each such endomorphism
gives compatible lifts.

By Faltings' isogeny theorem \cite[\S5, Satz~4, p.~360]{Faltings}, the natural map
\[
  R\otimes_{\ZZ}\ZZ_\ell\longrightarrow \End_{G_L}(T_\ell A)
\]
is an isomorphism after tensoring with $\QQ_\ell$. To see the integral assertion,
put $M=R\otimes_{\ZZ}\ZZ_\ell$. The reduction of
$M\to\End_{\ZZ_\ell}(T_\ell A)$ modulo $\ell$ is the injection
$R/\ell R\hookrightarrow\End(A[\ell])$ proved above. Thus the image of $M$ is
saturated. Indeed, if $\ell T$ lies in the image, its preimage lies in $\ell M$,
and cancellation of $\ell$ shows that $T$ also lies in the image. Clearing powers
of $\ell$ now gives $\End_{G_L}(T_\ell A)=M$.

On $T_\ell A/\ell T_\ell A=A[\ell]$, the element $u\otimes c$ acts as
$(c\bmod\ell)\,u|_{A[\ell]}$. Thus
\[
  \bigcap_{n\ge1}V_n=
  \im\bigl(\End_{G_L}(T_\ell A)\longrightarrow\End(A[\ell])\bigr)=R/\ell R.
\]
Since $(V_n)$ is a descending chain in a finite-dimensional space, it reaches its
intersection after finitely many steps. Thus both bounds attain
$\operatorname{rank}_{\ZZ}R$. Equality of two successive upper bounds alone does
not certify stabilization.

When the bounds agree, the pivot columns for $W_n$ select
$\operatorname{rank}_{\ZZ}R$ endomorphisms. A nontrivial rational relation among them
would give a primitive integral relation, contradicting independence modulo $\ell$.
They therefore form the required rational basis.
\end{proof}

We return to the morphism $a\colon Y\to A$ and the line $\ell_\alpha\subset V_A$.

\begin{prop}\label{elltest}
A morphism to an elliptic curve pulls a regular differential back to $\alpha$ if and
only if
\begin{equation}\label{endtest}
  v^*V_A=\ell_\alpha\qquad
  \text{for some }0\ne v\in\End^0(A).
\end{equation}
This condition is decidable.
\end{prop}

\begin{proof}
Suppose \eqref{endtest} holds. Clear denominators in $v$. In characteristic zero
$v\ne0$ gives $\dim v(A)=\operatorname{rank}v^*=1$. Thus $v(A)$ is elliptic.
Since $a^*v^*V_A=\kk\alpha$, the map $v\circ a\colon Y\to v(A)$ pulls a regular
differential back to $\alpha$.

Conversely, a morphism realizing $\alpha$ induces a quotient $q\colon\Alb(Y)\to E'$
onto an elliptic curve. Choose $n>0$ killing $\ker\varphi$. Then $[n]$ factors as
$\psi\circ\varphi$ for a map $\psi\colon A\to\Alb(Y)$. Thus $\varphi^{-1}=\psi/n$
in the isogeny category and $(\varphi^*)^{-1}=\psi^*/n$, since $[n]^*$ acts by $n$
on all regular one-forms by translation invariance. Put $q'=q\varphi^{-1}$.
If $a_0\colon Y\to\Alb(Y)$ is the Albanese map, then $a=\varphi\circ a_0$ and
$q'\circ\varphi=q$. Hence $a^*(q')^*H^0(E',\Omega^1_{E'})=\kk\alpha$.
Poincar\'e's complete reducibility theorem
\cite[Ch.~5, \S5.3, Theorem~5.3.7, p.~126]{BL} gives a nonzero $i\colon E'\to A$.
Since $i^*$ surjects onto the one-dimensional space $H^0(E',\Omega^1_{E'})$, we obtain
\[
  v=iq'\ne0,\qquad v^*V_A=(q')^*H^0(E',\Omega^1_{E'})=\ell_\alpha.
\]

It remains to decide \eqref{endtest}. Let $\rho\colon V_A\to V_A/\ell_\alpha$ be the
quotient map and consider
\[
  \Phi_\alpha\colon\End^0(A)\longrightarrow
  \operatorname{Hom}_{\kk}(V_A,V_A/\ell_\alpha),\qquad
  v\longmapsto\rho\circ v^*.
\]
This map is $\QQ$-linear since pullback on invariant differentials is dual to the
differential at the origin. For $0\ne v\in\ker\Phi_\alpha$, the space $v^*V_A$ is nonzero in
characteristic zero and is contained in the line $\ell_\alpha$. Hence
\eqref{endtest} is equivalent to $\ker\Phi_\alpha\ne0$.
If the kernel is nonzero, clearing denominators shows that it contains a nonzero
endomorphism, which enumeration will eventually find. Enumeration alone, however, cannot
certify that the kernel is zero.

Apply Lemma~\ref{endrank} over a number field of definition of $A$. When the bounds
agree, the pivot columns for $W_n$ give a $\QQ$-basis $v_1,\ldots,v_t$ of $\End^0(A)$.
Identify $V_A$ with $T^*_0 A$ by evaluation at the identity. The tangent space to
the graph of $v_j$ at $(0,0)$ is the graph of $(dv_j)_0$, so its linear equations
give the matrix of $v_j^*=(dv_j)_0^\vee$. We can thus compute each $\Phi_\alpha(v_j)$.
Condition \eqref{endtest} becomes
\[
  \sum_{j=1}^t x_j\,\rho\circ v_j^*=0,\qquad
  (x_1,\ldots,x_t)\in\QQ^t\setminus\{0\}.
\]
Expanding the entries in a rational basis of a common number field gives a linear
system over $\QQ$. The map $(x_j)\mapsto\sum_j x_jv_j$ identifies its rational
nullspace with $\ker\Phi_\alpha$. If this space is zero, \eqref{endtest} fails.
Otherwise, clearing denominators in a nonzero solution gives an endomorphism $v$
with elliptic image, and $v\circ a$ realizes $\alpha$ by the first part of the proof.
\end{proof}

Example~\ref{quartic} applies this criterion to a family of plane foliations.

\subsection{Recognition and descent}\label{sec:recognition}
A successful test gives a rational first integral on a cover. The following lemma
shows that rational integrability descends.

\begin{lem}\label{descent}
Let $L/K$ be a finite extension of function fields over $\kk$. If the extension of
a $\kk$-derivation $\delta$ of $K$ kills some $r\in L\setminus\kk$, then $\delta$
kills some element of $K\setminus\kk$.
\end{lem}

\begin{proof}
For the monic minimal polynomial of $r$ we have
\[
  r^n+\sum_{j<n}a_jr^j=0
  \quad\Longrightarrow\quad
  \sum_{j<n}\delta(a_j)r^j=0.
\]
Minimality gives $\delta(a_j)=0$ for all $j$. As $\kk$ is algebraically closed and
$r\notin\kk$, some $a_j$ lies in $K\setminus\kk$ and gives the required element.
\end{proof}

\begin{prop}\label{recognition}
Let $\theta$ be a rational frame of $N^*_{\GG}$ over $\kk$ and let $W\in K^*$
solve \eqref{frame}, where $K=\kk(X)$. For $u^{12}=W$ one can test the two conditions
\[
  [K(u):K]\in\{1,2,3,4,6\},\qquad
  u\theta=\lambda\,dr/r\ \text{ or an elliptic pullback}.
\]
Here $\lambda\in\kk^*$, $r$ is nonconstant and the elliptic pullback is as in
Proposition~\ref{elltest}. Success implies rational integrability. Every $W$ obtained
in Proposition~\ref{forms} over $\kk$ passes the test, as does each nonzero scalar
multiple.
\end{prop}

\begin{proof}
On an affine open where $W$ is invertible, decompose $Z^{12}=W$ into irreducible
components over $\kk$. Any component gives $K(u)$, since all roots differ by roots
of unity. Its degree divides twelve, so only degree twelve fails the first condition.

Resolution \cite{Hironaka} gives a smooth projective model $Y$ of $K(u)$. One finds such a
model by enumerating projective varieties with birational maps in both directions,
checking smoothness and the two compositions. By separability $\alpha=u\theta$ is
nonzero. On $Y$ apply
\[
  \begin{cases}
    \text{Proposition~\ref{log}}&\text{if $\alpha$ has a pole},\\
    \text{Proposition~\ref{elltest}}&\text{if $\alpha$ is regular}.
  \end{cases}
\]
A rational form without divisorial poles on $Y$ is regular.

In the logarithmic case take $r$ on $Y$. In the elliptic case pull back a nonconstant
rational function from the elliptic curve. In each case the resulting function has
differential proportional to $\alpha=u\theta$ over $\kk(Y)$. The function is therefore
constant along the lifted foliation, and Lemma~\ref{descent} gives a first integral in $K$.

For $W$ constructed in Proposition~\ref{forms}, Lemma~\ref{base} gives both the
required degree and the asserted form of $\alpha$. Scaling $W$ only rescales $\alpha$.
\end{proof}

For $\omega=dx$ and $W=1$, the cover has degree one and $x$ is a first integral.
Yet $dx$ has a double pole at infinity, which rules out both a logarithmic and an
elliptic pullback. After the first bounded search fails, \eqref{quotient} and the two
degree bounds justify testing just one candidate.

\begin{rem}\label{rem:plane-factorization}
In the plane unique factorization gives
\[
  [K(u):K]=12/a,\qquad
  a=\gcd\bigl(12,\{|\ord_C W|:C\subset\mathbb A^2\}\bigr),
\]
with $a=12$ for constant $W$. On a general surface an integral divisor $\divv(W)/a$
may represent a nonzero torsion class. Factoring in $K[Z]$ avoids this ambiguity.
\end{rem}
\subsection{The two bounded searches}\label{sec:searches}
The next lemma converts a bound on poles into a finite search.

\begin{lem}\label{denom}
For very ample $H$, let $P_w$ be the polar divisor of $w\in\kk(X)^*$.
If $H\cdot P_w\le k$, then $w$ is a quotient of sections of $\OO_X(kH)$.
\end{lem}

\begin{proof}
A general linear projection $\rho:X\to\PP^2$ in the embedding by $H$
is finite since $H$ is ample. For $P_w=\sum n_iC_i$ the projection
formula gives
\[
  \sum_i n_i\deg\rho(C_i)\le H\cdot P_w\le k.
\]
Pull back the product of the equations of $\rho(C_i)$ with exponents
$n_i$ and multiply by a power of a linear form to reach degree $k$.
The resulting section $s$ vanishes along $P_w$. By normality $ws$ is
regular and $w=(ws)/s$.
\end{proof}

For the surface computation, fix a projective embedding of $X$ with
hyperplane class $H$. At the generic point of a prime divisor $C$, write
the rational conormal frame $\theta$ in a regular basis of $\Omega_X^1$
with coefficients $a_1,a_2$. A generator of the saturated conormal line
is primitive, so its section $\theta$ has divisor $D_\theta$ with
\[
  \ord_C D_\theta=\min\{\ord_C a_1,\ord_C a_2\}.
\]
The coefficient divisors on finitely many charts therefore give
$D_\theta$. Write $D=D_+-D_-$ for the positive and negative parts of
any divisor. Since $\OO_X(D_\theta)=N_{\GG}^*$, we obtain
\[
  c=-H\cdot D_\theta,\qquad
  K_{\GG}\cdot H=K_X\cdot H+c,\qquad
  K_X\cdot H=2p_a(H)-2-H^2.
\]
Here $p_a(H)$ is the genus of a general hyperplane section. The Hilbert
polynomial gives $H^2$ and $p_a(H)$, so all these numbers can be computed
from the equations of $X$ and $\GG$.

In the plane write $f=U_1/U_2$ and $W=A_1/A_2$. Clearing denominators
in \eqref{integral} and \eqref{pde} gives
\begin{align}
  (U_2\,dU_1-U_1\,dU_2)\wedge\omega&=0,\label{finitefirst}\\
  \omega\wedge(A_2\,dA_1-A_1\,dA_2)&=12A_1A_2\,d\omega.\label{finiteeq}
\end{align}
Require $U_1,U_2$ to be linearly independent and $A_1,A_2$ to be
nonzero. On a surface replace $\omega$ by $\theta$ and use a common
local frame for each pair of sections. The derivatives of the frame
cancel.

At fixed bounds these conditions on coefficients are constructible.
Elimination decides both searches and yields coefficients over $\kk$
when a solution exists. The equations use only the input foliation.

\subsection{Proofs of the main results}\label{sec:proofs}

\begin{proof}[Proof of Theorem~\ref{main}]
\emph{Decision.} Reduce the foliation and check the eigenvalue condition
of Lemma~\ref{local}. If it fails, no first integral exists. Otherwise
compute $M_0$ and $B_*$ from Proposition~\ref{trichotomy} and
Lemma~\ref{cancel}. These bounds use only the reduction and the input
equation.

First solve \eqref{finitefirst} with $\deg U_i\le M_0$. A solution proves
existence. Otherwise solve \eqref{finiteeq} with $\deg A_i\le B_*$. Any two
rational functions $W=A_1/A_2$ found by the second search are then
proportional. By \eqref{quotient} a nonconstant quotient would be a first
integral of degree at most $2B_*<M_0$.

If the first search fails but a first integral exists, then $M>M_0$.
By Corollary~\ref{planefactor}, the function $W$ constructed in
Proposition~\ref{forms} occurs in the second search. This $W$ and its
nonzero scalar multiples pass the test in Proposition~\ref{recognition}.

Conversely, a positive cover test gives an integral by descent. Hence an
empty second search or a failed test on one solution rules out
integrability. Both searches terminate by elimination.

\emph{Construction.} Suppose the answer is positive. We obtain a bound
for the final search from a first integral $h$ in $K=\kk(X)=\kk(x,y)$.
If the first search succeeded, take $h=U_1/U_2$.

If the cover test succeeded, put $L=K(u)$, where $u^{12}=W$. In the
logarithmic case take $r$ from $u\omega=\lambda\,dr/r$. In the elliptic
case let $r$ be the pullback of a nonconstant ratio of homogeneous
coordinates on the elliptic image. In both cases $r\in L\setminus\kk$
is killed by the extension of $\delta=Q\partial_x-P\partial_y$, as in
the proof of Proposition~\ref{recognition}.

Compute $1,r,r^2,\ldots$ in the basis $1,u,\ldots,u^{[L:K]-1}$ over
$K$ until the first $K$-linear dependence. Normalizing the leading
coefficient to one gives the minimal polynomial relation
\[
  r^s+\sum_{j=0}^{s-1}a_jr^j=0,\qquad
  a_j\in K,\qquad s\le [L:K]\le 6.
\]
By the proof of Lemma~\ref{descent}, $\delta(a_j)=0$ for every $j$ and
at least one $a_j$ is nonconstant. Take $h$ to be any such coefficient.

In either case write $h=H_1/H_2$ in lowest terms and put
$D=\deg h=\max\{\deg H_1,\deg H_2\}$. Solve \eqref{finitefirst} with
$\deg U_i\le m$ in increasing order of $m$, using the ranges
\[
  \begin{cases}
    1\le m\le D & \text{if the first search succeeded,}\\
    M_0<m\le D & \text{if the cover test succeeded.}
  \end{cases}
\]
In the second case the first search has already excluded all degrees up
to $M_0$. Since $h$ satisfies \eqref{integral}, the search succeeds by
$m=D$. At the first success the quotient has degree exactly $m$, since
a quotient of smaller degree would have been found earlier. It is
primitive by the degree formula following Lemma~\ref{local}.

To compute the genus, homogenize the coprime numerator and denominator
of this primitive integral to degree $m$. At the center of each blowup
$\pi_i$ let $\mu_i$ be the smaller of the vanishing orders of the two
local generators of the transformed pencil. Pull back both generators
and divide by the $\mu_i$-th power of a local equation of the new
exceptional curve before proceeding to the next center. By
Lemma~\ref{local} the resulting pencil on $X$ is base point free.
Writing $E_i^*$ for the total transform on $X$ of the $i$-th exceptional
curve, we obtain
\[
  F=mH-\sum_{i=1}^r\mu_i E_i^*,\qquad
  K_X=-3H+\sum_{i=1}^r E_i^*.
\]
The classes $H,E_1^*,\ldots,E_r^*$ are orthogonal with respective
self-intersections $1,-1,\ldots,-1$.
In particular $F^2=0$ gives the check $\sum_i\mu_i^2=m^2$.
The general fiber is smooth and connected, so adjunction gives
\[
  g(F)=1+\tfrac12 K_X\cdot F
      =1+\tfrac12\Bigl(\sum_{i=1}^r\mu_i-3m\Bigr).\qedhere
\]
\end{proof}

\begin{proof}[Proof of Corollary~\ref{curves}]
Theorem~\ref{main} and the Darboux--Jouanolou theorem \cite{Jouanolou}
decide whether there are infinitely many invariant curves. If so, let
$f$ be the primitive integral found. The restriction of $f$ to the
normalization of any invariant curve is constant, since its differential
vanishes. Each such curve is therefore a component of a pencil member.
Hence
\[
  C\text{ irreducible and invariant}\quad\Longrightarrow\quad
  \deg C\le\deg f.
\]
A general member is irreducible and attains equality.
\end{proof}

\begin{proof}[Proof of Theorem~\ref{surface}]
If the reduced foliation fails the eigenvalue condition of
Lemma~\ref{local}, it admits no first integral. Otherwise, with $H$,
$\theta$ and $D_\theta$ as in Section~\ref{sec:searches}, the two searches
use
\[
  \begin{aligned}
    U_i&\in H^0(X,\OO_X(k_0H)), & k_0&=\max\{2M_0+|c|,\,2k\},\\
    A_i&\in H^0(X,\OO_X(kH)),   & k&=B_*+12H\cdot(D_\theta)_+.
  \end{aligned}
\]
Suppose a fibration exists. Riemann--Roch on $B$ gives a nonconstant
function with poles bounded by $(b+1)z$ for $z\in B$. By \eqref{normal}
its pullback has polar degree at most
\[
  (b+1)M\le 2M-c/2\le 2M+|c|/2.
\]
By Lemma~\ref{denom}, the first search yields an integral whenever
$M\le M_0$.

If the first search fails and an integral exists, then $M>M_0$.
By Lemma~\ref{cancel} the function in Proposition~\ref{forms} satisfies
\[
  H\cdot(\divv W)_-\le H\cdot(\divv\tau)_-+12H\cdot(D_\theta)_+\le k.
\]
By Lemma~\ref{denom}, this $W$ occurs in the second search and passes
the test by Proposition~\ref{recognition}.

The quotient of two candidates is a ratio of sections of $\OO_X(2kH)$.
Since $2k\le k_0$, multiplying numerator and denominator by a common
nonzero section of $\OO_X((k_0-2k)H)$ gives a quotient of sections of
the degree prescribed in the first search. By \eqref{quotient} it must be
constant if that search failed.

Conversely, a positive test gives an integral by descent. Thus if the
first search fails, we decide integrability by the second search and at
most one test. Both terminate by Section~\ref{sec:searches} and
Proposition~\ref{recognition}.
\end{proof}
\section{Examples}\label{sec:examples}

We first study two pencils, isolating the effect of reducible fibers in
Example~\ref{conics} and of multiple fibers in Example~\ref{halphen}.
In the first two examples $H$ is the pullback of a plane line.
Example~\ref{quartic} addresses both parts of Theorem~\ref{main}.
Starting from a family of plane differential equations, we determine which
members admit a rational first integral and construct a primitive one in
each such case.

\begin{exa}[Equality for a pencil of conics]\label{conics}
The conics through four general points form a pencil of degree $M=2$ with
three reducible fibers and no nonreduced fibers, so \eqref{normal} gives $d=2$.
Choose one line from each reducible fiber. The strict transform of each
chosen line has $m=e=1$ and self-intersection $-1$. Equality holds in
\eqref{summed} since $3(1-1/2)=3/2=d-1+1/M$. Thus the coefficient of $1/M$
in the plane bound of Theorem~\ref{estimate} cannot be decreased, even when
every fiber is reduced.
\end{exa}

\begin{exa}[Multiple fibers in Halphen pencils]\label{halphen}
Blow up eight general points on a smooth plane cubic and a ninth distinct
point chosen so that $\OO_D(D)$ has order $h\ge 2$ on the strict transform
$D$. Then $D^2=0$ and $D\sim -K_X$. Since $D$ is irreducible, it follows
that $-K_X$ is nef. Thus $|hD|$ is a Halphen pencil by Cantat and Dolgachev
\cite[Proposition~2.2(ii), p.~868]{CD}. Its fiber $hD$ has reduced degree
$D_z=3$ and total degree $M=3h$. The contribution $M-D_z=3(h-1)$ of this
fiber to the sum in \eqref{normal} grows solely through the multiplicity.
Since the threshold $M_0$ in Proposition~\ref{trichotomy} depends on the
reduction, the growth of $M$ alone does not imply $M>M_0$.
\end{exa}

\begin{exa}[A quartic cover and the elliptic test]\label{quartic}
In this family $W$ is fixed while the slope determines integrability and
the primitive degree. On $E'\colon y^2=x^3-x$ let
$\sigma(x,y)=(-x,\iota y)$, where $\iota^2=-1$.
For $(T_1,T_2)\in E'^2$, with $T_j=(x_j,y_j)$, put
\[
 s=x_1/x_2,\qquad t=y_1/y_2,\qquad
 D_1=t^2-s,\qquad D_2=t^2-s^3,\qquad \Delta=s^3-s.
\]
The diagonal action fixes $s,t$ and has order four. Since $x_2^2=D_1/D_2$,
adjoining $x_2,y_2$ has degree at most four. Thus $\kk(s,t)$ is the
invariant field.

For $\xi\in\kk$ put $\omega_\xi=P_\xi\,ds+Q_\xi\,dt$, where
\[
 2P_\xi=2t^3+\xi(3s^2-1)t^2+(s^3-3s)t-2\xi s^3,\qquad
 Q_\xi=-\Delta(s+\xi t).
\]
The coefficients are coprime since $P_\xi$ is monic in $t$ and
$P_\xi(-\xi t,t)=t^2(t+\xi)(1+\xi^3t)$.
The homogeneous parts of degree four satisfy
$sP_{\xi,4}+tQ_{\xi,4}=s^3t(\xi t-s)/2\ne 0$.
Thus the foliation has degree $d=4$ for every $\xi$.
Differentiating $x_2^2=D_1/D_2$ gives
\[
 \alpha_\xi:=\frac{dx_1}{y_1}+\xi\frac{dx_2}{y_2}=u\,\omega_\xi,\qquad
 u=\frac{x_2}{y_2D_1D_2},\qquad
 W=u^{12}=\frac{1}{D_1^9D_2^9\Delta^6}.
\]
Indeed, $y_2^2=x_2(x_2^2-1)$ and $x_2^2-1=\Delta/D_2$ give
$u^4=1/(D_1^3D_2^3\Delta^2)$.
As $\sigma^*u=\iota u$, $u$ generates the quartic extension. Since
$\alpha_\xi$ is closed, $W$ solves \eqref{pde} for every $\xi$, with
$\deg W=63$. The cover therefore meets the degree condition in
Proposition~\ref{recognition} for every slope. Since $\alpha_\xi$ is regular on
$E'^2$, it cannot be a nonzero multiple of $dr/r$, which has poles for
every nonconstant rational function $r$. It remains to decide whether the
line $\kk\alpha_\xi$ comes from an elliptic quotient, as in
Proposition~\ref{elltest}.

A first integral gives an irreducible curve $C\subset E'^2$ annihilated
by $\alpha_\xi$. The difference map on $C\times C$ pulls $\alpha_\xi$ back
to zero, so its image $C-C$ is a curve by separability. For each $x\in C$,
$C-x=C-C$. Thus every difference stabilizes $C$, and $C-C$ is an elliptic
subgroup. The form descends to the quotient. Thus a first integral forces
\eqref{endtest} for $A=E'^2$ with the identity as Albanese map.

We first compute a basis of $\End^0(A)$ by Lemma~\ref{endrank}.
Take $K_0=\QQ$, $L=\QQ(A[3])$ and $\ell=7$.
Begin the enumeration with the eight maps $E_{jk},\sigma E_{jk}$ for
$1\le j,k\le 2$, where $E_{jk}$ sends the $k$-th coordinate to the
$j$-th factor and is zero elsewhere. Since $\sigma^2=[-1]$ and $-1$ is
not a square modulo $7$, the actions of the identity and $\sigma$ on
$E'[7]$ are linearly independent over $\mathbb F_7$.
The four matrix blocks therefore give $\dim W_8=8$.

For the upper bound a single Frobenius element suffices. At the good prime
$61$ a direct count gives $\#E'(\mathbb F_{61})=72$. The eight nonzero
points of order three on the reduction are
$(4,\pm 11)$, $(13,\pm 7)$, $(48,\pm 16)$, $(57,\pm 1)$.
Reduction is injective on torsion of order prime to $61$
\cite[Proposition~VII.3.1(b)]{Silverman}.
All the geometric $3$-torsion points of the reduction are
$\mathbb F_{61}$-rational. Since reduction commutes with the action of the
decomposition group and is injective on $A[3]$, an arithmetic Frobenius
at $61$ fixes $A[3]$ and belongs to $G_L$.
Its matrix $B$ on $E'[7]$ has characteristic polynomial
$T^2-(61+1-72)T+61=T^2+10T+61$ modulo $7$
\cite[Theorem~V.2.3.1]{Silverman}. The discriminant is $3$ modulo $7$, so the
polynomial is irreducible. On $A[7]$ Frobenius acts by
$\operatorname{diag}(B,B)$. Each block of a matrix in $V_1$ therefore
commutes with $B$ and lies in the two-dimensional algebra $\mathbb F_7[B]$.
Consequently
\[
 8=\dim W_8\le \operatorname{rank}_{\ZZ}\End(A)
       \le\dim V_8\le\dim V_1\le 8.
\]
The bounds agree at stage eight, and the eight maps give a $\QQ$-basis of
$\End^0(A)=M_2(\QQ(\iota))$.
The equality $\dim W_8=\dim V_1$ already certifies the rank,
so there is no need to compute $A[7^8]$.

We now apply Proposition~\ref{elltest}. Since $\sigma^*(dx/y)=\iota\,dx/y$,
the rows of the matrix of $v$ give the coefficients of $v^*(dx_j/y_j)$
in the basis $dx_1/y_1,dx_2/y_2$. Thus $v\in\ker\Phi_{\alpha_\xi}$
precisely when each row $(a,b)\in\QQ(\iota)^2$ satisfies $b=\xi a$.
For $\xi\in\QQ(\iota)$ each row has one free parameter in $\QQ(\iota)$.
Otherwise both rows vanish. Hence
\[
 \dim_{\QQ}\ker\Phi_{\alpha_\xi}=
 \begin{cases}
 4&\text{if }\xi\in\QQ(\iota),\\
 0&\text{if }\xi\notin\QQ(\iota).
 \end{cases}
\]
For $\xi=1$ the row $(1,1)$ gives an elliptic quotient, whereas for
$\xi=\sqrt 2$ the kernel is zero and no rational first integral exists.

To construct the integral, write $\xi=b/a$ in lowest terms in $\ZZ[\iota]$
and put $h(T_1,T_2)=[a]T_1+[b]T_2$, with $[\iota]=\sigma$.
Since $h^*(dx/y)=a\alpha_\xi$, the invariant function
$f_{a,b}=(x\circ h)^2$ is a plane first integral. By B\'ezout, the fiber
of $h$ through $(R_1,R_2)$ is parametrized isomorphically by
\[
 Q\longmapsto(R_1+[b]Q,R_2-[a]Q),\qquad h(R_1,R_2)=R.
\]
The general fiber of $x^2$ is a four-point $\sigma$-orbit. The action
permutes the four corresponding fibers of $h$ simply transitively, so each
maps birationally onto the same plane fiber. Thus $f_{a,b}$ is primitive.
Its general fiber is birational to $E'$ and hence has geometric genus one.

The descent in Lemma~\ref{descent} is explicit here. The generator of the
diagonal action sends $r=x\circ h$ to $-r$. Hence $r$ has minimal
polynomial $T^2-f_{a,b}$ over $\kk(s,t)$.
Its nonconstant coefficient $-f_{a,b}$ is primitive, so the degree obtained
by descent is already minimal for this choice of $r$. If we take
$r=y\circ h$ instead, its four conjugates are $\iota^j r$ for
$0\le j<4$. Since $y^4=x^2(x^2-1)^2$, the minimal polynomial is now
\[
 T^4-f_{a,b}(f_{a,b}-1)^2 .
\]
The nonconstant coefficient gives a degree-three function of the
primitive integral. Thus even on this fixed cover the choice of $r$
matters.

For $R\notin E'[2]$, the points $T_1,T_2$ cannot both be two-torsion.
The following table gives the poles of a general linear combination of
$1,s,t$ under this parametrization.
\[
 \begin{array}{r|cccc}
 & T_1=O & T_2=(0,0) & T_2=(1,0) & T_2=(-1,0)\\
 \hline
 \text{pole order} &3&2&1&1\\
 \text{number of points} &\mathrm N(b)&\mathrm N(a)&\mathrm N(a)&\mathrm N(a)
 \end{array}
\]
Indeed $x,y$ have poles of orders $2,3$ at $O$, and each nonzero $[c]$
is \'etale of degree $\mathrm N(c)=c\bar c$. For $b=0$ the first locus
is empty. Summing the pole orders gives
\[
 \deg f_{a,b}=4\mathrm N(a)+3\mathrm N(b),\qquad
 \deg f_{1,N}=3N^2+4\quad(N\in\ZZ).
\]
For $N=1$ the addition law gives the degree-seven integral
\[
 f_1:=f_{1,1}=\frac{(s+1)^2(t-s)^4}{(s-1)^2(t^2-s)(t^2-s^3)} .
\]
Thus $\xi=1$ and $\xi=\sqrt 2$ give the same degree-$63$ solution of
\eqref{pde} and the same quartic cover. The first slope gives a pencil
of degree seven, whereas the second admits no rational first integral.
It is the elliptic criterion \eqref{endtest} that selects precisely the
slopes $\xi\in\QQ(\iota)$.

For all sufficiently large $|N|$, the algorithm of Theorem~\ref{main}
reaches the second search. To justify the comparison with $M_0$, we
construct a single surface on which all the foliations are reduced.
Blow up $A[2]$ before taking the diagonal quotient. Since $\sigma^2=[-1]$,
the action is free off $A[2]$, where $\alpha_N$ is nowhere vanishing.
At each point of $A[2]$ the stabilizer has order $m=2$ or $4$ and acts
by scalars in local additive coordinates $X,Y$ chosen so that
$\alpha_N=dY$. In the chart $Y=Xv$ the quotient has coordinates
$z=X^m,v$ and the saturated form is $v\,dz+mz\,dv$, with a single saddle.
The foliation is regular in the other chart.

The birational map $[1:s:t]$ from this smooth quotient to $\PP^2$ admits
a common resolution by point blowups on both sides
\cite[Ch.~V, \S5]{Hart}, independent of $N$. Blowing up a regular point
creates a saddle of ratio $-1$. At a saddle of ratio $-a/b$, a blowup
replaces $(a,b)$ by $(a,a+b)$ and $(a+b,b)$ up to order. Thus the fixed
number of blowups gives uniform bounds for $n$ and $R$ on the common
resolution. This surface dominates the reduction of Section~\ref{sec:pre},
since each non-reduced singularity must be blown up and blowups at
distinct points commute. Neither $n$ nor $R$ decreases under further
blowups, so the bounds hold on the reduction as well.
The displayed formulas for $P_N,Q_N$ give $d=4$.
Hence the threshold $M_0$ in Proposition~\ref{trichotomy} is uniformly bounded.

Consequently $3N^2+4>M_0$ for large $|N|$, and the first search
\eqref{finitefirst} fails. As $63\le B_*$, Corollary~\ref{planefactor} shows that
$W$ is the unique candidate up to scale in the second search \eqref{finiteeq}.
The elliptic quotient $h$ then certifies integrability.
For this quotient and the choice $r=x\circ h$, the nonconstant
coefficient of the minimal polynomial is $-f_{1,N}$. Thus this choice
already yields a primitive first integral.
\end{exa}
\section{Conclusion}\label{sec:conclusion}
We combine the multisection inequality with logarithmic and elliptic pullback
tests to decide rational integrability on smooth projective surfaces over $\kk$.
For plane foliations we also compute a primitive first integral, its degree and
the geometric genus of its general fiber. In this setting, possible refinements
of the degree bounds for the two searches \eqref{finitefirst} and \eqref{finiteeq} merit
further study. These bounds concern only the decision step, and sharpening them
would not by itself imply polynomial running time.

The cost of writing down an integral already depends on the choice of representation.
Take $p=2^k$ with $k\ge 1$ in the degree-one example of Section~\ref{sec:intro},
put $q=1$, and change coordinates by $x=X+Y+1$, $y=Y$. The form
\[
  pY\,dX+\bigl((p-1)Y-X-1\bigr)\,dY
\]
has binary input length $O(k)$ and primitive integral $Y/(X+Y+1)^p$.
Every other primitive integral differs from this one by a fractional linear
transformation. Its relatively prime numerator and denominator therefore
span the same two-dimensional space as $Y$ and $(X+Y+1)^p$.
Their combined support contains every monomial of total degree at most $p$.
Even a sparse list of the two polynomials must record at least
$\binom{p+2}{2}$ terms. This lower bound concerns expanded output.
The complexity of deciding existence, or of constructing an integral given by
an arithmetic circuit, remains to be studied.
\section*{Funding}
Bo Huang's work is supported by the National Natural Science Foundation of China (NSFC 12671551), Beijing Natural Science Foundation (1262015) and China Scholarship Council
(202506020199).

Kefeng Liu is partially supported by the National Key Research and Development Program of China (grant 2024YFA1013201), the Natural Science Foundation of Chongqing
(grant CSTB2024NSCQ-LZX0040), and the Special Project of Chongqing Municipal Science
and Technology Bureau (grant 2025CCZ015).

Liangdi Zhang is supported by the National Natural Science Foundation of China
(grant 12601080), the General Program of the Natural Science Foundation of Chongqing
(grant CSTB2026NSCQ-GPX1340), the Scientific Research Foundation of Chongqing University of Technology (grant 2026ZDZ012), the Youth Project of the Science and Technology
Research Program of Chongqing Education Commission of China (grant KJQN202601108),
and the Chongqing Natural Science Foundation Innovation and Development Joint Fund
(grant CSTB2025NSCQ-LZX0059).

\section*{Declaration of AI use}
The authors used ChatGPT for preliminary proof development, numerical experiments, and
proofreading, and OpenAI Codex to revise the exposition, cross-references, and typesetting.
The authors take full responsibility for the content of this article.


\begin{thebibliography}{99}

\bibitem{BL}
C. Birkenhake and H. Lange,
\emph{Complex Abelian Varieties},
2nd ed., Grundlehren der mathematischen Wissenschaften \textbf{302}, Springer, 2004.

\bibitem{BCCW}
A. Bostan, G. Chèze, T. Cluzeau and J.-A. Weil,
\emph{Efficient algorithms for computing rational first integrals and Darboux polynomials of planar polynomial vector fields},
Math. Comp. \textbf{85} (2016), 1393--1425.

\bibitem{Brunella}
M. Brunella,
\emph{Birational Geometry of Foliations},
IMPA Monographs \textbf{1}, Springer, Cham, 2015.

\bibitem{CampilloCarnicer}
A. Campillo and M. M. Carnicer,
\emph{Proximity inequalities and bounds for the degree of invariant curves by foliations of $\mathbb{P}^2_{\mathbb{C}}$},
Trans. Amer. Math. Soc. \textbf{349} (1997), 2211--2228.

\bibitem{CD}
S. Cantat and I. Dolgachev,
\emph{Rational surfaces with a large group of automorphisms},
J. Amer. Math. Soc. \textbf{25} (2012), 863--905.

\bibitem{Carnicer}
M. M. Carnicer,
\emph{The Poincaré problem in the nondicritical case},
Ann. of Math. (2) \textbf{140} (1994), 289--294.

\bibitem{CLN}
D. Cerveau and A. Lins Neto,
\emph{Holomorphic foliations in CP(2) having an invariant algebraic curve},
Ann. Inst. Fourier (Grenoble) \textbf{41} (1991), no. 4, 883--903.

\bibitem{Cheze}
G. Chèze,
\emph{Computation of Darboux polynomials and rational first integrals with bounded degree in polynomial time},
J. Complexity \textbf{27} (2011), 246--262.

\bibitem{CC}
G. Chèze and T. Combot,
\emph{Symbolic computations of first integrals for polynomial vector fields},
Found. Comput. Math. \textbf{20} (2020), 681--752.

\bibitem{Combot}
T. Combot,
\emph{Reduction of symbolic first integrals of planar vector fields},
\href{https://arxiv.org/abs/2111.10809v1}{arXiv:2111.10809v1} (2021).

\bibitem{CLO}
D. A. Cox, J. Little and D. O'Shea,
\emph{Ideals, Varieties, and Algorithms},
4th ed., Undergraduate Texts in Mathematics, Springer, 2015.

\bibitem{Darboux}
G. Darboux,
\emph{Mémoire sur les équations différentielles algébriques du premier ordre et du premier degré},
Bull. Sci. Math. Astron. (2) \textbf{2} (1878), 60--96, 123--144, 151--200.

\bibitem{EFS}
D. Eisenbud, G. Fløystad and F.-O. Schreyer,
\emph{Sheaf cohomology and free resolutions over exterior algebras},
Trans. Amer. Math. Soc. \textbf{355} (2003), 4397--4426.

\bibitem{FPR}
P. Fernández, L. Puchuri and R. Rosas,
\emph{Foliations on $\mathbb{P}^2$ with only one singular point},
Geom. Dedicata \textbf{216} (2022), Paper No. 59.

\bibitem{GM}
C. Galindo and F. Monserrat,
\emph{The Poincaré problem, algebraic integrability and dicritical divisors},
J. Differential Equations \textbf{256} (2014), 3614--3633.

\bibitem{GMP}
C. Galindo, F. Monserrat and E. Pérez-Callejo,
\emph{Algebraic integrability with bounded genus},
J. Differential Equations \textbf{440} (2025), 113466.

\bibitem{GMol}
Y. Genzmer and R. Mol,
\emph{Local polar invariants and the Poincaré problem in the dicritical case},
J. Math. Soc. Japan \textbf{70} (2018), 1419--1451.

\bibitem{Hart}
R. Hartshorne,
\emph{Algebraic Geometry},
Graduate Texts in Mathematics \textbf{52}, Springer, 1977.

\bibitem{Hironaka}
H. Hironaka,
\emph{Resolution of singularities of an algebraic variety over a field of characteristic zero, I, II},
Ann. of Math. (2) \textbf{79} (1964), 109--203, 205--326.

\bibitem{Jou78}
J.-P. Jouanolou,
\emph{Hypersurfaces solutions d'une équation de Pfaff analytique},
Math. Ann. \textbf{232} (1978), 239--245.

\bibitem{Jouanolou}
J.-P. Jouanolou,
\emph{Équations de Pfaff algébriques},
Lecture Notes in Math. \textbf{708}, Springer, 1979.

\bibitem{LN}
A. Lins Neto,
\emph{Some examples for the Poincaré and Painlevé problems},
Ann. Sci. École Norm. Sup. (4) \textbf{35} (2002), 231--266.

\bibitem{Lombardo}
D. Lombardo,
\emph{Computing the geometric endomorphism ring of a genus-2 Jacobian},
Math. Comp. \textbf{88} (2019), 889--929.

\bibitem{LT}
X. Lü and S.-L. Tan,
\emph{The Poincaré problem for a foliated surface},
\href{https://arxiv.org/abs/2404.16293v2}{arXiv:2404.16293v2} (2024).

\bibitem{Extactic}
J. V. Pereira,
\emph{Vector fields, invariant varieties and linear systems},
Ann. Inst. Fourier (Grenoble) \textbf{51} (2001), 1385--1405.

\bibitem{Pereira}
J. V. Pereira,
\emph{On the Poincaré problem for foliations of general type},
Math. Ann. \textbf{323} (2002), 217--226.

\bibitem{PS}
J. V. Pereira and R. Svaldi,
\emph{Effective algebraic integration in bounded genus},
Algebr. Geom. \textbf{6} (2019), 454--485.

\bibitem{Poi91}
H. Poincaré,
\emph{Sur l'intégration algébrique des équations différentielles du premier ordre et du premier degré},
Rend. Circ. Mat. Palermo \textbf{5} (1891), 161--191.

\bibitem{Poi97}
H. Poincaré,
\emph{Sur l'intégration algébrique des équations différentielles du premier ordre et du premier degré},
Rend. Circ. Mat. Palermo \textbf{11} (1897), 193--239.

\bibitem{Risch}
R. H. Risch,
\emph{The solution of the problem of integration in finite terms},
Bull. Amer. Math. Soc. \textbf{76} (1970), 605--608.

\bibitem{Seidenberg}
A. Seidenberg,
\emph{Reduction of singularities of the differential equation $A\,dy=B\,dx$},
Amer. J. Math. \textbf{90} (1968), 248--269.

\bibitem{Silverberg}
A. Silverberg,
\emph{Fields of definition for homomorphisms of abelian varieties},
J. Pure Appl. Algebra \textbf{77} (1992), 253--262.

\bibitem{Stichtenoth}
H. Stichtenoth,
\emph{Algebraic Function Fields and Codes},
2nd ed., Graduate Texts in Mathematics \textbf{254}, Springer, 2009.

\bibitem{Vassiliadis}
S. Vassiliadis,
\emph{Explicit bounds on foliated surfaces and the Poincaré problem},
\href{https://arxiv.org/abs/2511.08388v1}{arXiv:2511.08388v1} (2025).

\bibitem{Voisin}
C. Voisin,
\emph{Hodge Theory and Complex Algebraic Geometry II},
Cambridge Studies in Advanced Mathematics \textbf{77}, Cambridge University Press, 2003.

\bibitem{Faltings}
G. Faltings,
\emph{Endlichkeitssätze für abelsche Varietäten über Zahlkörpern},
Invent. Math. \textbf{73} (1983), 349--366. Erratum, Invent. Math. \textbf{75} (1984), 381.

\bibitem{Silverman}
J. H. Silverman,
\emph{The Arithmetic of Elliptic Curves},
2nd ed., Graduate Texts in Mathematics \textbf{106}, Springer, 2009.

\end{thebibliography}
\end{document}